\documentclass{amsart}
\usepackage{amssymb}

\newtheorem{theorem}{Theorem}[section]
\newtheorem{lemma}[theorem]{Lemma}
\newtheorem{proposition}[theorem]{Proposition}
\newtheorem{conjecture}[theorem]{Conjecture}
\theoremstyle{definition}
\newtheorem{definition}[theorem]{Definition}
\theoremstyle{remark}
\newtheorem{remark}[theorem]{Remark}
\numberwithin{equation}{section}

\newcommand{\F}{\mathbb{F}}
\newcommand{\K}{\overline{\mathbb{F}}_q}
\newcommand{\cF}{\mathcal{F}}
\newcommand{\cG}{\mathcal{G}}
\newcommand{\cH}{\mathcal{H}}
\newcommand{\AAD}{\mathrm{AAD}}
\newcommand{\AS}{\mathrm{AS}}

\begin{document}

\title[A Complete Solution to a Conjecture on AAD and AS Families]{A Complete Solution to a Conjecture on Almost Affinely Disjoint and Almost Sparse Families}

\author[T. Ar{\i}kan]{Talha Ar{\i}kan}
\address{Department of Mathematics, Hacettepe University, 06800 Ankara, Türkiye}
\email{tarikan@hacettepe.edu.tr}

\author[K. Otal]{Kamil Otal}
\address{TÜB\.{I}TAK B\.{I}LGEM National Research Institute of Electronics and Cryptology, 41400 Kocaeli, Türkiye}
\email{kamil.otal@gmail.com}

\author[F. \"Ozbudak]{Ferruh \"Ozbudak}
\address{Faculty of Engineering and Natural Sciences, Sabanc{\i} University, 34956 Istanbul, Türkiye}
\email{ferruh.ozbudak@sabanciuniv.edu}


\begin{abstract}
A family of $k$-dimensional subspaces of $\mathbb{F}_q^n$ with pairwise trivial
intersection is called almost affinely disjoint (AAD) with parameter $L$ if each
coset $v+U$ of a member $U$, with $v\notin U$, meets at most $L$ members. We
construct AAD families of size $q^{n-2k}$ for all $n>2k$ and all $q$, with a
parameter $L$ which does not depend on $q$. This proves a conjecture of Liu,
Polyanskii, Vorobyev and Wachter-Zeh. The construction uses only multiplication of
polynomials. We also prove an inequality which contains the known upper bound on the
size as a special case. If $n-2k$ divides $k$, then we determine the smallest
possible value of $L$, and for this value of $L$ the largest possible size up to an
additive constant. For $n=2k+1$ we obtain larger families from arcs. Finally we
show that the analogous conjecture for almost sparse families follows from a theorem
of Dvir, Koll\'ar and Lovett on variety evasive sets.
\end{abstract}

\maketitle

\section{Introduction}\label{sec:intro}

Let $q$ be a prime power, let $\F_q$ be the finite field with $q$ elements, and let
$p$ be the characteristic of $\F_q$. Throughout the paper, $k$ and $n$ are positive
integers with $n>2k$, and we put $r=n-2k$. For a subspace $U$ of $\F_q^n$ and a
vector $v\in\F_q^n$ we put $v+U=\{v+u:u\in U\}$. A family $\cF$ of $k$-dimensional
subspaces of $\F_q^n$ is called a \emph{partial $k$-spread} if $U\cap W=\{0\}$ for
all $U,W\in\cF$ with $U\ne W$.

\begin{definition}[\cite{LPVW}]\label{def:aad}
Let $L\ge1$ be an integer and let $\cF$ be a partial $k$-spread in $\F_q^n$.
\begin{enumerate}
\item[(i)] $\cF$ is called an \emph{$[n,k,L]_q$-AAD family} (almost affinely
disjoint family) if for each $U\in\cF$ and each $v\in\F_q^n\setminus U$, the set
$v+U$ has a common element with at most $L$ members of $\cF$.
\item[(ii)] $\cF$ is called an \emph{$[n,k,L]_q$-AS family} (almost sparse family)
if each subspace of dimension $k+1$ of $\F_q^n$ has a nonzero common element with at
most $L$ members of $\cF$.
\end{enumerate}
\end{definition}

AAD families with $n=2k+1$ were introduced by Polyanskii and Vorobyev \cite{PV} in
order to construct primitive batch codes. The general definitions are due to Liu,
Polyanskii, Vorobyev and Wachter-Zeh \cite{LPVW}. AS families are closely related to
the subspace designs of Guruswami and Xing \cite{GX}, which are used in list
decoding, see also \cite{GK}. AAD families are also related to covering Grassmannian
codes \cite{YJ}. For $L\ge2$, an $[n,k,L]_q$-AS family is an $[n,k,L-1]_q$-AAD
family (Lemma \ref{l:as}).

It is proved in \cite{LPVW} that an $[n,k,L]_q$-AAD family $\cF$ satisfies
\begin{equation}\label{bound}
|\cF|\le 1+L\,\frac{q^{n-k}-1}{q^k-1}.
\end{equation}
The right-hand side is approximately $Lq^{n-2k}$. Let $m^{\AAD}_q(n,k,L)$ and
$m^{\AS}_q(n,k,L)$ denote the largest size of an $[n,k,L]_q$-AAD family and of an
$[n,k,L]_q$-AS family, respectively.

\begin{conjecture}[\cite{LPVW}]\label{conj}
For all positive integers $k$ and $n$ with $n>2k$ there exists an integer $L=L(n,k)$
such that
\[
\limsup_{q\to\infty}\,\log_q m^{\AAD}_q(n,k,L)=n-2k
\quad\text{and}\quad
\limsup_{q\to\infty}\,\log_q m^{\AS}_q(n,k,L)=n-2k .
\]
\end{conjecture}

By \eqref{bound} and Lemma \ref{l:as}, both values are at most $n-2k$ for each fixed $L$. For AAD
families, Conjecture \ref{conj} was known if $k\le2$ \cite{LPVW}, if $n-2k$ divides
$k$ \cite{ADOO,DAA,DAOO,PV}, and in the cases which follow from these by an
extension of the field. For AS families it was known if $k=1$ or $n=2k+1$
\cite{LPVW}. We give more details in Section \ref{sec:comp}. In this paper we prove
Conjecture \ref{conj} for all $n>2k$. For AAD families we prove more: we give
explicit families with exactly $q^{n-2k}$ members for every prime power $q$, and the
value of $L$ is small.

Our construction is as follows. For an integer $m\ge1$ let $P_m$ denote the set of
the polynomials in $\F_q[x]$ of degree smaller than $m$. It is a vector space of
dimension $m$ over $\F_q$. Let $k,r\ge1$ and $n=2k+r$. We identify $\F_q^n$ with
$P_k\times P_{k+r}$. For $g\in P_{r+1}$ we put
\[
U_g=\{(f,fg):f\in P_k\}\subseteq P_k\times P_{k+r}.
\]
This is a subspace of dimension $k$. Let $\cG_1$ be the set of the polynomials
\[
c_1+c_2x+\cdots+c_rx^{r-1}+\bigl(c_1^2+c_2^3+\cdots+c_r^{r+1}\bigr)x^r,
\qquad c_1,\ldots,c_r\in\F_q.
\]
For $r\ge2$ let $\omega_1,\ldots,\omega_r$ be a basis of $\F_{q^r}$ over $\F_q$, let
$N(y)=y^{1+q+\cdots+q^{r-1}}$ be the norm map from $\F_{q^r}$ to $\F_q$, and let
$\cG_2$ be the set of the polynomials
\[
c_1+c_2x+\cdots+c_rx^{r-1}+N(c_1\omega_1+\cdots+c_r\omega_r)\,x^r,
\qquad c_1,\ldots,c_r\in\F_q.
\]

\begin{theorem}\label{t1}
Let $k\ge1$ and $r\ge1$ be integers, let $n=2k+r$, and let $q$ be a prime power.
Put $\beta=\binom{k+r-1}{r}$.
\begin{enumerate}
\item[(i)] The family $\{U_g:g\in\cG_1\}$ is an $[n,k,r\beta]_q$-AAD family with
$q^r$ members.
\item[(ii)] If $r\ge2$, then the family $\{U_g:g\in\cG_2\}$ is an
$[n,k,(r-1)\beta]_q$-AAD family with $q^r$ members.
\end{enumerate}
\end{theorem}

If we apply Theorem \ref{t1} over the field $\F_{q^d}$, where $d$ is the greatest
common divisor of $n$ and $k$, then we obtain the following theorem.

\begin{theorem}\label{t2}
Let $n>2k$ and put $d=\gcd(n,k)$, $k'=k/d$ and $r'=(n-2k)/d$. For each prime power
$q$ there exists an $[n,k,L]_q$-AAD family of size $q^{n-2k}$ with
\[
L=\max\{1,r'-1\}\binom{k'+r'-1}{r'}.
\]
If $n-2k$ divides $k$, then $L=k/(n-2k)$. In particular, Conjecture \ref{conj} is
true for AAD families.
\end{theorem}

Our next two theorems are bounds.

\begin{theorem}\label{t3}
Let $\cF$ be an $[n,k,L]_q$-AAD family and let $r=n-2k$. Let $t$ be an integer with
$1\le t\le\lceil k/r\rceil$. Then
\begin{equation}\label{ineq}
\binom{|\cF|-1}{t}\bigl(q^{\,k-(t-1)r}-1\bigr)\le\binom{L}{t}\bigl(q^{\,k+r}-1\bigr).
\end{equation}
In particular, if $|\cF|\ge\lceil k/r\rceil+1$, then $L\ge\lceil k/r\rceil$.
\end{theorem}

\begin{theorem}\label{t4}
Let $r=n-2k$. Assume that $r$ divides $k$ and put $t=k/r$. Then an $[n,k,t]_q$-AAD
family has at most $q^{r}+t+1$ members.
\end{theorem}

For $t=1$ the inequality \eqref{ineq} is the bound \eqref{bound}. For $t\ge2$ it
gives new information if $n<3k$. Assume that $r=n-2k$ divides $k$. Then the family
in Theorem \ref{t2} has $q^r$ members and $L=k/r$. If $q^r>k/r$, then this is the
smallest possible value of $L$ for a family of this size by Theorem \ref{t3}.
Moreover, by Theorem \ref{t4} the size $q^r$ is the largest possible size for
$L=k/r$ up to at most $k/r+1$ members, while the bound \eqref{bound} is
approximately $(k/r)\,q^{r}$.

For $n=2k+1$ the largest size known before was $q$, see \cite{ADOO,DAOO}. We
obtain larger families, and in some cases we find the largest possible size.

\begin{theorem}\label{t5}
Let $k\ge1$ be an integer and let $q$ be a prime power.
\begin{enumerate}
\item[(i)] There exists a $[2k+1,k,k]_q$-AAD family with $q+1$ members if $q$ is
odd, and with $q+2$ members if $q$ is even.
\item[(ii)] If $k$ is smaller than the characteristic of $\F_q$, then a
$[2k+1,k,k]_q$-AAD family has at most $q+2$ members.
\item[(iii)] If $q$ is even, then there exists a $[5,2,2]_q$-AAD family with $q+3$
members, and this is the largest possible size of a $[5,2,2]_q$-AAD family.
\end{enumerate}
\end{theorem}

Hence the largest size of a $[2k+1,k,k]_q$-AAD family is $q+1$ or $q+2$ if $q$ is
odd and $k<p$. Part (iii) shows that the bound in Theorem \ref{t4} cannot be
improved in general. Our last theorem is on AS families.

\begin{theorem}\label{t6}
Let $n>2k$. There exist an integer $L=L(n,k)$ and infinitely many prime powers $q$
such that there exists an $[n,k,L]_q$-AS family with at least $q^{n-2k}/L$ members.
In particular, Conjecture \ref{conj} is true for AS families.
\end{theorem}

The proof of Theorem \ref{t6} is different from the other proofs. It uses a theorem
of Dvir, Koll\'ar and Lovett \cite{DKL} on sets which have only a few common points
with each algebraic set of a given dimension and degree. By Lemma \ref{l:as},
Theorem \ref{t6} also gives AAD families. But the value of $L$ in Theorem \ref{t6}
is very large, and we obtain it only for infinitely many $q$, for example for
$q=2^m$, where $m$ is a sufficiently large prime. In Theorems \ref{t1} and \ref{t2}
the value of $L$ is small, all $q$ are covered, and the proofs are elementary. On
the other hand, for $k\ge2$ the families in Theorem \ref{t1} are not AS families
with a number $L$ which does not depend on $q$ (Remark \ref{r:notas}).

The paper is organized as follows. Section \ref{sec:prel} contains the tools that
we need. In Section \ref{sec:constr} we prove Theorems \ref{t1} and \ref{t2}, in
Section \ref{sec:bounds} Theorems \ref{t3} and \ref{t4}, in Section \ref{sec:arcs}
Theorem \ref{t5}, and in Section \ref{sec:as} Theorem \ref{t6}. In Section
\ref{sec:comp} we compare our results with the known results.

\section{Preliminaries}\label{sec:prel}

\subsection{Projections}
The following lemma describes the AAD property in a quotient space. We use it in
almost all proofs.

\begin{lemma}\label{l:proj}
Let $\cF$ be a partial $k$-spread in $\F_q^n$, let $U\in\cF$, and let $\pi$ be a
surjective linear map from $\F_q^n$ to a vector space $E$ of dimension $n-k$ with
kernel $U$.
\begin{enumerate}
\item[(i)] If $W\in\cF$ and $W\ne U$, then $\pi(W)$ is a subspace of dimension $k$
of $E$.
\item[(ii)] Let $v\in\F_q^n$ and $W\in\cF$. The set $v+U$ has a common element with
$W$ if and only if $\pi(v)\in\pi(W)$.
\item[(iii)] The family $\cF$ is an $[n,k,L]_q$-AAD family if and only if for each
$U\in\cF$ and a map $\pi$ as above, each nonzero vector of $E$ lies in $\pi(W)$ for
at most $L$ members $W\ne U$ of $\cF$.
\end{enumerate}
\end{lemma}

\begin{proof}
(i) The kernel of the restriction of $\pi$ to $W$ is $W\cap U=\{0\}$.

(ii) If $v+u=w$ with $u\in U$ and $w\in W$, then $\pi(v)=\pi(w)\in\pi(W)$.
Conversely, if $\pi(v)=\pi(w)$ with $w\in W$, then $w-v\in U$, and hence
$w=v+(w-v)$ is a common element of $v+U$ and $W$.

(iii) We have $v\notin U$ if and only if $\pi(v)\ne0$, and each nonzero vector of
$E$ is of the form $\pi(v)$. If $v\notin U$, then $v+U$ has no common element with
$U$. Hence the statement follows from (ii).
\end{proof}

For example, the bound \eqref{bound} follows from Lemma \ref{l:proj}: the
$|\cF|-1$ subspaces $\pi(W)$ contain $q^k-1$ nonzero vectors each, and each of the
$q^{n-k}-1$ nonzero vectors of $E$ lies in at most $L$ of them.

\begin{lemma}\label{l:as}
Let $L\ge2$. An $[n,k,L]_q$-AS family is an $[n,k,L-1]_q$-AAD family.
\end{lemma}

\begin{proof}
Let $\cF$ be an $[n,k,L]_q$-AS family, let $U\in\cF$ and $v\in\F_q^n\setminus U$.
The subspace $T$ generated by $U$ and $v$ has dimension $k+1$. It contains $U$, and
it contains $v+U$. All elements of $v+U$ are nonzero. Hence each member of $\cF$
which has a common element with $v+U$ has a nonzero common element with $T$, and it
is different from $U$. Since $U$ also has a nonzero common element with $T$, there
are at most $L-1$ such members.
\end{proof}

\begin{lemma}\label{l:field}
Let $d\ge1$ be an integer. If there exists an $[n,k,L]_{q^d}$-AAD family with $M$
members, then there exists a $[dn,dk,L]_q$-AAD family with $M$ members.
\end{lemma}

\begin{proof}
The space $\F_{q^d}^{\,n}$ is a vector space of dimension $dn$ over $\F_q$. A
subspace of dimension $k$ over $\F_{q^d}$ is a subspace of dimension $dk$ over
$\F_q$. The conditions in Definition \ref{def:aad}(i) depend only on the sets $U$,
$W$ and $v+U$, and these sets do not change.
\end{proof}

\subsection{Divisors of polynomials}
For integers $m\ge0$ and $j$ we put $\binom{m}{j}=0$ if $j<0$ or $j>m$. The degree
of a nonzero polynomial $f$ is denoted by $\deg f$.

\begin{lemma}\label{l:div}
Let $w\in\F_q[x]$ be a nonzero polynomial of degree $m$ and let $j\ge0$ be an
integer. Then $w$ has at most $\binom{m}{j}$ monic divisors of degree $j$ in
$\F_q[x]$.
\end{lemma}

\begin{proof}
In the algebraic closure of $\F_q$ we have $w=a(x-\rho_1)\cdots(x-\rho_m)$. By
unique factorization, a monic divisor of degree $j$ of $w$ is of the form
$\prod_{i\in I}(x-\rho_i)$, where $I$ is a subset of $\{1,\ldots,m\}$ with $j$
elements. There are $\binom{m}{j}$ such subsets.
\end{proof}

\subsection{Arcs}
A set $S$ of vectors of $\F_q^m$ is called an \emph{arc} if any $m$ elements of $S$
are linearly independent. We need the following theorem of Ball.

\begin{theorem}[{\cite[Theorem 1.7]{B}}]\label{t:ball}
Let $m$ be a positive integer with $m\le p$. Then an arc in $\F_q^m$ has at most
$q+1$ elements.
\end{theorem}

We also need sets of points in the plane $\F_q^2$ such that no three of them are on
a line. Here a line is a set $\{u+tu':t\in\F_q\}$ with $u,u'\in\F_q^2$ and
$u'\ne(0,0)$.

\begin{lemma}\label{l:oval}
The following statements are true.
\begin{enumerate}
\item[(i)] Let $q$ be odd and let $\nu$ be a nonsquare in $\F_q$. The set of the
points $(a,b)\in\F_q^2$ with $a^2-\nu b^2=1$ has $q+1$ elements, and each line
contains at most two of them.
\item[(ii)] Let $q$ be even and let $\delta\in\F_q$ be such that $y^2+y+\delta$ has
no root in $\F_q$. The set of the points $(a,b)\in\F_q^2$ with
$a^2+ab+\delta b^2\in\{0,1\}$ has $q+2$ elements, and each line contains at most two
of them.
\end{enumerate}
\end{lemma}

\begin{proof}
Let $Q(a,b)=a^2-\nu b^2$ in (i) and $Q(a,b)=a^2+ab+\delta b^2$ in (ii). Let
$\theta\in\F_{q^2}$ be a root of $y^2-\nu$ or of $y^2+y+\delta$, respectively. Then $\theta\notin\F_q$, and hence each element of $\F_{q^2}$ can be
written in a unique way as $a+b\theta$ with $a,b\in\F_q$. Moreover
$Q(a,b)=(a+b\theta)(a+b\theta^q)$ is the norm of $a+b\theta$ from $\F_{q^2}$ to
$\F_q$. The norm is a surjective homomorphism from the multiplicative group of
$\F_{q^2}$ to the multiplicative group of $\F_q$. Hence $Q(a,b)=1$ has exactly
$q+1$ solutions, and $Q(a,b)=0$ only for $(a,b)=(0,0)$. This gives the number of
elements.

Consider a line $\{u+tu':t\in\F_q\}$. Then $Q(u+tu')=Q(u')t^2+\beta t+Q(u)$ with
some $\beta\in\F_q$, and $Q(u')\ne0$. Hence $Q(u+tu')=1$ for at most two values of
$t$. This proves (i), and it proves (ii) for the lines which do not contain $(0,0)$.
If the line contains $(0,0)$, then we can take $u=(0,0)$. The equation $Q(u')t^2=1$
has exactly one solution $t$, since $q$ is even. Hence this line contains exactly
two points of the set.
\end{proof}

\subsection{Algebraic sets}
Let $\K$ be the algebraic closure of $\F_q$. An \emph{algebraic set} in $\K^N$ is
the set of the common zeros of some polynomials in $N$ variables with coefficients
in $\K$. Each algebraic set is the union of finitely many irreducible components.
Its \emph{dimension} is the largest dimension of a component, and its \emph{degree}
is the sum of the degrees of its components, see \cite{H}. We use the following
facts.
\begin{enumerate}
\item[(a)] The set of the zeros of a polynomial of degree at most $e$, where
$e\ge1$, has degree at most $e$.
\item[(b)] If $X$ and $Y$ are algebraic sets in $\K^N$, then the degree of
$X\cap Y$ is at most the product of the degrees of $X$ and $Y$ (B\'ezout
inequality \cite{H}).
\item[(c)] If $\varphi\colon\K^D\to\K^N$ is a map given by polynomials, then the
image of $\varphi$ is contained in an algebraic set of dimension at most $D$.
\end{enumerate}
The next theorem is a special case of a theorem of Dvir, Koll\'ar and Lovett.

\begin{theorem}[{\cite[Theorem 2.1 and Corollary 6.1]{DKL}}]\label{t:dkl}
Let $1\le D\le N$ and $\delta\ge1$ be integers, and let $d_1>d_2>\cdots>d_N>\delta$
be pairwise relatively prime integers. Let $q>N$ be a prime power such that
$d_1,\ldots,d_N$ are relatively prime to $q-1$. Then there exists a set
$S\subseteq\F_q^N$ with $q^{N-D}$ elements such that each algebraic set in $\K^N$ of
dimension $D$ and degree at most $\delta$ contains at most
$\delta\, d_1d_2\cdots d_D$ elements of $S$.
\end{theorem}

In \cite{DKL} the set $S$ is the set of the solutions in $\F_q^N$ of the equations
$\sum_{j=1}^{N}\gamma_j^{\,i}x_j^{d_j}=0$ for $i=1,\ldots,D$, where
$\gamma_1,\ldots,\gamma_N$ are different nonzero elements of $\F_q$.

\section{The construction}\label{sec:constr}

Let $k,r\ge1$ be integers and $n=2k+r$. As in Section \ref{sec:intro} we identify
$\F_q^n$ with $P_k\times P_{k+r}$, and for $g\in P_{r+1}$ we consider the subspace
$U_g=\{(f,fg):f\in P_k\}$. Note that $fg\in P_{k+r}$ for $f\in P_k$, and that $U_g$
has dimension $k$, since the linear map $f\mapsto(f,fg)$ is injective.

A \emph{line} of the vector space $P_{r+1}$ is a set $\{g+ch:c\in\F_q\}$ with
$g,h\in P_{r+1}$ and $h\ne0$. The following proposition is our main tool.

\begin{proposition}\label{p:main}
Let $k,r,s\ge1$ be integers. Let $\cG$ be a subset of $P_{r+1}$ such that each line
of $P_{r+1}$ contains at most $s+1$ elements of $\cG$. Then $\{U_g:g\in\cG\}$ is a
$[2k+r,k,L]_q$-AAD family with $|\cG|$ members and with
\[
L=s\binom{k+r-1}{r}.
\]
\end{proposition}

\begin{proof}
Let $g,g'\in P_{r+1}$ with $g\ne g'$. If $(f,fg)=(f',f'g')$ with $f,f'\in P_k$,
then $f=f'$ and $f(g-g')=0$, and hence $f=0$. This shows that
$U_g\cap U_{g'}=\{0\}$. Hence $\{U_g:g\in\cG\}$ is a partial $k$-spread with
$|\cG|$ members.

Let $g\in\cG$. The map
\[
\pi_g\colon P_k\times P_{k+r}\to P_{k+r},\qquad \pi_g(a,b)=b-ag,
\]
is linear and surjective, and its kernel is $U_g$. For $g'\in P_{r+1}$ we have
$\pi_g(f,fg')=f(g'-g)$, and hence
\begin{equation}\label{image}
\pi_g(U_{g'})=\{f(g'-g):f\in P_k\}.
\end{equation}
Let $w\in P_{k+r}$ be a nonzero polynomial. By Lemma \ref{l:proj}(iii) we have to
show that $w\in\pi_g(U_{g'})$ for at most $L$ elements $g'\ne g$ of $\cG$. Let
$\cH(w)$ be the set of the monic polynomials $h\in\F_q[x]$ such that
\begin{equation}\label{hw}
h \text{ divides } w,\qquad \deg h\le r,\qquad \deg w-\deg h\le k-1 .
\end{equation}
Let $g'\in\cG$ with $g'\ne g$ and $w\in\pi_g(U_{g'})$. We write $g'-g=c\,h$, where
$c\in\F_q\setminus\{0\}$ and $h$ is monic. By \eqref{image} we have $w=f\,c\,h$ with
$f\in P_k$. Then $h$ divides $w$, $\deg h\le r$ and $\deg w-\deg h=\deg f\le k-1$,
and hence $h\in\cH(w)$. The element $g'=g+ch$ is determined by the pair
$(h,c)$. For a given $h$, the line $\{g+ch:c\in\F_q\}$ contains $g$ and at most $s$
further elements of $\cG$, and hence there are at most $s$ possible values of $c$.
Therefore
\begin{equation}\label{count}
\bigl|\{g'\in\cG:g'\ne g,\ w\in\pi_g(U_{g'})\}\bigr|\le s\,|\cH(w)| .
\end{equation}

It remains to show that
\begin{equation}\label{hbound}
|\cH(w)|\le\binom{k+r-1}{r}.
\end{equation}
Let $m=\deg w$ and $e=k+r-1-m$. Then $0\le e$, since $w\in P_{k+r}$. By \eqref{hw},
the degree of a polynomial in $\cH(w)$ is $r-i$ for some $i$ with $0\le i\le e$. By
Lemma \ref{l:div} and by the Vandermonde identity we obtain
\[
|\cH(w)|\le\sum_{i=0}^{e}\binom{m}{r-i}
\le\sum_{i=0}^{e}\binom{e}{i}\binom{m}{r-i}=\binom{m+e}{r}=\binom{k+r-1}{r}.
\]
This proves \eqref{hbound}, and the proposition follows from \eqref{count}.
\end{proof}

\begin{lemma}\label{l:lines}
Let $r\ge1$.
\begin{enumerate}
\item[(i)] Each line of $P_{r+1}$ contains at most $r+1$ elements of $\cG_1$.
\item[(ii)] If $r\ge2$, then each line of $P_{r+1}$ contains at most $r$ elements
of $\cG_2$.
\end{enumerate}
\end{lemma}

\begin{proof}
Let $\cG$ be one of the sets $\cG_1$ and $\cG_2$. A line which contains an element
$g$ of $\cG$ is of the form $\{g+ch:c\in\F_q\}$, and we can assume that $h$ is
monic. Let $g$ be given by $c_1,\ldots,c_r$, and let
$h=h_1+h_2x+\cdots+h_{r+1}x^r$. If $h_1=\cdots=h_r=0$, then $h=x^r$, and $g+ch$
is not in $\cG$ for $c\ne0$, since an element of $\cG$ is determined by its
coefficients of $1,x,\ldots,x^{r-1}$. Now assume that $h_1,\ldots,h_r$ are not all
zero.

(i) Let $\cG=\cG_1$. Then $g+ch\in\cG_1$ if and only if $c$ is a root of the
polynomial
\[
\Phi(z)=\sum_{i=1}^r (c_i+h_iz)^{i+1}-\sum_{i=1}^r c_i^{\,i+1}-h_{r+1}z .
\]
Let $i$ be the largest index with $i\le r$ and $h_i\ne0$. Then $\Phi$ has degree
$i+1$, since $i+1\ge2$ and the coefficient of $z^{i+1}$ is $h_i^{\,i+1}\ne0$. Since
$\Phi(0)=0$, there are at most $i\le r$ nonzero roots $c$. Hence the line contains
at most $r+1$ elements of $\cG_1$.

(ii) Let $r\ge2$ and $\cG=\cG_2$. Put $y=c_1\omega_1+\cdots+c_r\omega_r$ and
$b=h_1\omega_1+\cdots+h_r\omega_r$. Then $b\ne0$. For $c\in\F_q$ we have
$N(y+cb)=\prod_{j=0}^{r-1}\bigl(y^{q^j}+c\,b^{q^j}\bigr)$. Hence $g+ch\in\cG_2$ if
and only if $c$ is a root of the polynomial
\[
\Psi(z)=\prod_{j=0}^{r-1}\bigl(y^{q^j}+b^{q^j}z\bigr)-N(y)-h_{r+1}z
\]
with coefficients in $\F_{q^r}$. Its degree is $r$, since $r\ge2$ and the
coefficient of $z^r$ is $N(b)\ne0$. Since $\Psi(0)=0$, there are at most $r-1$
nonzero roots $c$. Hence the line contains at most $r$ elements of $\cG_2$.
\end{proof}

\begin{proof}[Proof of Theorem \ref{t1}]
Both sets $\cG_1$ and $\cG_2$ have $q^r$ elements. By Lemma \ref{l:lines} we can
apply Proposition \ref{p:main} to $\cG_1$ with $s=r$, and for $r\ge2$ to $\cG_2$
with $s=r-1$.
\end{proof}

\begin{proof}[Proof of Theorem \ref{t2}]
We have $n/d=2k'+r'$. If $r'=1$, then we apply Theorem \ref{t1}(i), and if
$r'\ge2$, then we apply Theorem \ref{t1}(ii), with $k'$, $r'$ and the field
$\F_{q^d}$. We obtain an $[n/d,k',L]_{q^d}$-AAD family with $(q^d)^{r'}=q^{n-2k}$
members and with the value of $L$ in the theorem. By Lemma \ref{l:field} there
exists an $[n,k,L]_q$-AAD family of the same size. If $n-2k$ divides $k$, then
$d=n-2k$ and $r'=1$, and hence $L=k'=k/(n-2k)$. Finally, $L$ does not depend on
$q$, and hence $\log_q m^{\AAD}_q(n,k,L)\ge n-2k$ for all $q$. Together with
\eqref{bound} this proves Conjecture \ref{conj} for AAD families.
\end{proof}

\begin{remark}\label{r:matrix}
Let $r=1$. Then $\cG_1=\{c+c^2x:c\in\F_q\}$, and Theorem \ref{t1}(i) gives a
$[2k+1,k,k]_q$-AAD family with $q$ members. This is the family of \cite{ADOO} and
\cite{DAOO}. In these papers the members are row spaces of matrices, and the rows
$(\alpha,\alpha^2,0,\ldots,0)$, $(0,\alpha,\alpha^2,0,\ldots,0)$, $\ldots$ of the
matrices are the coefficients of the polynomials $x^i(\alpha+\alpha^2x)$. With
matrices, the condition on $v+U$ becomes a condition on a determinant. In our
description it becomes a condition on the divisors of a polynomial, and for $r=1$
we need only that a polynomial of degree at most $k$ has at most $k$ roots.
\end{remark}

\begin{remark}\label{r:gk}
If we write the pair $(a,b)$ as the polynomial $ax^{k+r}+b$ of degree smaller than
$2k+r$, then $U_g$ is the set of the multiples $f\cdot(x^{k+r}+g)$ with $f\in P_k$.
Subspaces of this form, with the polynomials $\prod_{i=0}^{t-1}(x-\alpha\gamma^i)$
instead of $x^{k+r}+g$, are used in \cite[Section 4.1]{GK} for subspace designs.
\end{remark}

\begin{remark}\label{r:notas}
Let $k\ge2$. The families in Theorem \ref{t1} are not $[n,k,L]_q$-AS families with
$L<q$. Indeed, let $B$ be a subspace of dimension $k$ of $P_{k+r}$ which contains
$1$ and $x^r$, and let $T$ be the set of the pairs $(c,b)$ with $c\in\F_q$ and
$b\in B$. Then $T$ is a subspace of dimension $k+1$ of $P_k\times P_{k+r}$. For
each $c\in\F_q$ the polynomial $g=c+c^2x^r$ is in $\cG_1$, and $(1,g)$ is a nonzero
common element of $U_g$ and $T$. Hence $T$ has a nonzero common element with at
least $q$ members of the family. For $\cG_2$ we take $g=c+c^{\,r}N(\omega_1)x^r$.
\end{remark}

\section{The bounds}\label{sec:bounds}

In this section $\cF$ is an $[n,k,L]_q$-AAD family and $r=n-2k$. We fix a member $U$
of $\cF$ and a surjective linear map $\pi\colon\F_q^n\to E$ with kernel $U$, where
$E=\F_q^{k+r}$. Let $W_1,\ldots,W_M$ be the members of $\cF$ which are different from
$U$, and put $V_i=\pi(W_i)$. Here $M=|\cF|-1$. By Lemma \ref{l:proj}, the subspaces
$V_1,\ldots,V_M$ of $E$ have dimension $k$, and each nonzero vector of $E$ lies in
$V_i$ for at most $L$ indices $i$. Note that the subspaces $V_i$ have codimension
$r$ in $E$.

\begin{proof}[Proof of Theorem \ref{t3}]
Let $1\le t\le\lceil k/r\rceil$. We count the pairs $(I,z)$, where $I$ is a subset
of $\{1,\ldots,M\}$ with $t$ elements and $z$ is a nonzero vector in
$\bigcap_{i\in I}V_i$. For each $I$ we have
\[
\dim\bigcap_{i\in I}V_i\ge k+r-tr=k-(t-1)r\ge1,
\]
since $t-1<k/r$. Hence for each $I$ there are at least $q^{k-(t-1)r}-1$ vectors
$z$, and the number of the pairs is at least
$\binom{M}{t}\bigl(q^{k-(t-1)r}-1\bigr)$. On the other hand, there are $q^{k+r}-1$
nonzero vectors $z$ in $E$, and each of them lies in $V_i$ for at most $L$ indices
$i$. Hence each $z$ belongs to at most $\binom{L}{t}$ pairs. This proves
\eqref{ineq}.

Now let $t=\lceil k/r\rceil$. If $L<t$, then the right-hand side of \eqref{ineq} is
zero. Since $q^{k-(t-1)r}-1>0$, we obtain $\binom{M}{t}=0$, and hence
$|\cF|-1=M<t$.
\end{proof}

For the proof of Theorem \ref{t4} we need a lemma. In this lemma the subspaces need
not be different.

\begin{lemma}\label{l:induction}
Let $r,t\ge1$ be integers and let $E$ be a vector space of dimension $(t+1)r$ over
$\F_q$. Let $V_1,\ldots,V_M$ be subspaces of dimension $tr$ of $E$ such that each
nonzero vector of $E$ lies in $V_i$ for at most $t$ indices $i$. Then
$M\le q^r+t$.
\end{lemma}

\begin{proof}
We use induction on $t$. Let $t=1$. Then the subspaces $V_i$ have dimension $r$,
and $V_i\cap V_j=\{0\}$ for $i\ne j$. Together they contain
$M(q^r-1)$ nonzero vectors, and $E$ has $q^{2r}-1$ nonzero vectors. Hence
$M\le(q^{2r}-1)/(q^r-1)=q^r+1$.

Let $t\ge2$ and assume that the lemma is true for $t-1$. If $M\le t$, then there is
nothing to prove. Let $M\ge t+1$, and let $2\le i\le M$. Since $V_1$ and $V_i$ have
codimension $r$ in $E$, we have $\dim(V_1\cap V_i)\ge(t-1)r$. Assume that
$\dim(V_1\cap V_i)>(t-1)r$. We choose $t-1$ further indices $j_1,\ldots,j_{t-1}$,
different from $1$ and $i$. Then
\[
\dim\bigl(V_1\cap V_i\cap V_{j_1}\cap\cdots\cap V_{j_{t-1}}\bigr)
\ge\dim(V_1\cap V_i)-(t-1)r>0 .
\]
Hence there is a nonzero vector which lies in $V_j$ for $t+1$ indices $j$. This is
not possible. Therefore $V_1\cap V_i$ has dimension $(t-1)r$ for
$i=2,\ldots,M$. These are $M-1$ subspaces of the space $V_1$ of dimension $tr$, and
each nonzero vector of $V_1$ lies in $V_1\cap V_i$ for at most $t-1$ indices
$i\ge2$. By the lemma for $t-1$ we obtain $M-1\le q^r+t-1$.
\end{proof}

\begin{proof}[Proof of Theorem \ref{t4}]
Let $k=tr$ and $L=t$. Then the subspaces $V_1,\ldots,V_M$ defined at the beginning
of this section satisfy the conditions of Lemma \ref{l:induction}. Hence
$|\cF|=M+1\le q^r+t+1$.
\end{proof}

\section{The case $n=2k+1$}\label{sec:arcs}

In this section $r=1$ and $n=2k+1$. We identify the polynomial $a+bx\in P_2$ with
the point $(a,b)$ of $\F_q^2$. Then the lines of $P_2$ are the lines of the plane
$\F_q^2$.

\begin{proof}[Proof of Theorem \ref{t5}\,(i)]
Let $\cG\subseteq P_2$ be the set in Lemma \ref{l:oval}(i) if $q$ is odd, and the
set in Lemma \ref{l:oval}(ii) if $q$ is even. Each line contains at most two
elements of $\cG$. By Proposition \ref{p:main} with $r=1$ and $s=1$, the family
$\{U_g:g\in\cG\}$ is a $[2k+1,k,k]_q$-AAD family with $|\cG|$ members.
\end{proof}

\begin{proof}[Proof of Theorem \ref{t5}\,(ii)]
Let $k<p$ and let $\cF$ be a $[2k+1,k,k]_q$-AAD family. If $|\cF|\le k+1$, then
$|\cF|\le p\le q$. Now let $|\cF|\ge k+2$. We use the notation at the beginning of
Section \ref{sec:bounds}. Here $E=\F_q^{k+1}$, $M=|\cF|-1\ge k+1$, and the subspaces
$V_1,\ldots,V_M$ have dimension $k$. Hence there are nonzero vectors
$a_1,\ldots,a_M\in\F_q^{k+1}$ such that $V_i=\{z\in E:a_i\cdot z=0\}$, where
$a_i\cdot z$ is the standard inner product. Let $I$ be a set of $k+1$ indices. If
the vectors $a_i$ with $i\in I$ are linearly dependent, then they generate a
subspace of dimension at most $k$, and there is a nonzero vector $z\in E$ with
$a_i\cdot z=0$ for all $i\in I$. This vector lies in $V_i$ for
$k+1$ indices $i$, and this is not possible. Hence the vectors $a_i$ with $i\in I$
are linearly independent. Since $M\ge k+1$, it follows that $a_1,\ldots,a_M$ are
different, and that they form an arc in $\F_q^{k+1}$. Since $k+1\le p$, Theorem
\ref{t:ball} gives $M\le q+1$, and hence $|\cF|\le q+2$.
\end{proof}

\begin{proof}[Proof of Theorem \ref{t5}\,(iii)]
Let $q$ be even and $k=2$. Then $\F_q^5=P_2\times P_3$. Let $\cG$ be the set in
Lemma \ref{l:oval}(ii), and let
\[
W=\{(0,b_0+b_2x^2):b_0,b_2\in\F_q\}.
\]
We show that $\cF=\{U_g:g\in\cG\}\cup\{W\}$ is a $[5,2,2]_q$-AAD family. It has
$q+3$ members. It is a partial $2$-spread by Proposition \ref{p:main}, since
$(f,fg)\in W$ only for $f=0$. We use Lemma \ref{l:proj}(iii).

First let $U=U_g$ with $g\in\cG$, and let $\pi_g$ be the map in the proof of
Proposition \ref{p:main}. Let $w\in P_3$ be a nonzero polynomial, and let $\cH(w)$
be defined by \eqref{hw}. By \eqref{count} and \eqref{hbound} with $s=1$, we have
$w\in\pi_g(U_{g'})$ for at most $|\cH(w)|\le2$ elements $g'\ne g$ of $\cG$. Moreover
$\pi_g(W)$ is the set of the polynomials $b_0+b_2x^2$. Hence, if the coefficient of
$x$ in $w$ is not zero, then $w$ lies in $\pi_g(X)$ for at most two members $X\ne U_g$
of $\cF$. Now let $w=w_0+w_2x^2$. If $w_2=0$, then $\cH(w)=\{1\}$. If $w_2\ne0$,
then $w=w_2(x+\sigma)^2$, where $\sigma\in\F_q$ and $\sigma^2=w_0/w_2$, since $q$ is
even. In this case $\cH(w)=\{x+\sigma\}$. Hence $|\cH(w)|=1$ in both cases, and
again $w$ lies in $\pi_g(X)$ for at most two members $X\ne U_g$.

Now let $U=W$. The map $\pi\colon P_2\times P_3\to P_2\times\F_q$ with
$\pi(a,b_0+b_1x+b_2x^2)=(a,b_1)$ is linear and surjective, and its kernel is $W$.
For $g=g_0+g_1x$ we have
\[
\pi(U_g)=\{(f_0+f_1x,\;f_0g_1+f_1g_0):f_0,f_1\in\F_q\}.
\]
Let $(a_0+a_1x,\beta)$ be a nonzero element of $P_2\times\F_q$. It lies in
$\pi(U_g)$ if and only if $a_1g_0+a_0g_1=\beta$. If $a_0=a_1=0$, then $\beta\ne0$,
and there is no such $g$. Otherwise the points $(g_0,g_1)$ with this property form a
line of $\F_q^2$, and this line contains at most two elements of $\cG$. Hence $\cF$
is a $[5,2,2]_q$-AAD family. By Theorem \ref{t4} with $r=1$ and $t=2$, a
$[5,2,2]_q$-AAD family has at most $q+3$ members.
\end{proof}

\section{Almost sparse families}\label{sec:as}

In this section we prove Theorem \ref{t6}. Let $N=k(n-k)$ and $D=N-(n-2k)$. We
identify the set of the $k\times(n-k)$ matrices with entries in $\K$ with $\K^N$.
For a $k\times(n-k)$ matrix $A$ with entries in $\F_q$ let
\[
U_A=\{(y,yA):y\in\F_q^k\}\subseteq\F_q^n .
\]
This is the row space of the matrix $[\,I_k\mid A\,]$. It is a subspace of dimension
$k$, and $U_A\ne U_{A'}$ if $A\ne A'$.

Let $T$ be a subspace of dimension $k+1$ of $\F_q^n$. Let the rows of the
$(k+1)\times n$ matrix $[\,T_1\mid T_2\,]$ be a basis of $T$, where $T_1$ has $k$
columns. Let $B_T$ be the set of the $k\times(n-k)$ matrices $A$ with entries in
$\K$ such that the rank of $T_2-T_1A$ is at most $k$.

\begin{lemma}\label{l:bt}
Let $T$ and $B_T$ be as above.
\begin{enumerate}
\item[(i)] Let $A$ be a $k\times(n-k)$ matrix with entries in $\F_q$. Then $U_A$
and $T$ have a nonzero common element if and only if $A\in B_T$.
\item[(ii)] $B_T$ is an algebraic set in $\K^N$ of dimension at most $D$ and of
degree at most $(k+1)^{\mu}$, where $\mu=\binom{n-k}{k+1}$.
\end{enumerate}
\end{lemma}

\begin{proof}
(i) The nonzero elements of $T$ are the vectors $(zT_1,zT_2)$ with
$z\in\F_q^{k+1}$, $z\ne0$. Such a vector is in $U_A$ if and only if $zT_2=zT_1A$,
that is, $z(T_2-T_1A)=0$. A nonzero vector $z$ with this property exists if and
only if the rank of the matrix $T_2-T_1A$ with $k+1$ rows is at most $k$.

(ii) The matrix $T_2-T_1A$ has $k+1$ rows and $n-k\ge k+1$ columns. Its rank is at
most $k$ if and only if its $\mu$ minors of order $k+1$ are zero. These minors are
polynomials of degree at most $k+1$ in the $N$ entries of $A$. Hence $B_T$ is an
algebraic set, and its degree is at most $(k+1)^{\mu}$ by the facts (a) and (b) in
Section \ref{sec:prel}.

We prove the bound on the dimension. Let $A\in B_T$. As in (i) there exists a
nonzero vector $z\in\K^{k+1}$ with $zT_1A=zT_2$. Then $zT_1\ne0$, since otherwise
$zT_2=0$ and $z[\,T_1\mid T_2\,]=0$, but the rows of $[\,T_1\mid T_2\,]$ are
linearly independent. We can multiply $z$ by a nonzero constant. Hence we can assume that
$z$ is in $H_i$ for some $i\in\{1,\ldots,k\}$, where $H_i$ is the set of the vectors
$z\in\K^{k+1}$ such that the $i$th entry of $zT_1$ is $1$. For $z\in H_i$, the
equation $zT_1A=zT_2$ holds if and only if
\[
A_{ij}=(zT_2)_j-\sum_{l\ne i}(zT_1)_l\,A_{lj}\qquad\text{for } j=1,\ldots,n-k .
\]
Hence $A$ is determined by $z$ and by the $(k-1)(n-k)$ entries of $A$ outside the
$i$th row, and the entries of $A$ are polynomials in these parameters. The set $H_i$
is empty, or it is defined by one linear equation in $\K^{k+1}$, and then we can
describe it by $k$ parameters. Since $k+(k-1)(n-k)=D$, the set $B_T$ is contained in
the union of the images of at most $k$ polynomial maps $\K^D\to\K^N$. By the fact
(c) in Section \ref{sec:prel}, its dimension is at most $D$.
\end{proof}

\begin{proof}[Proof of Theorem \ref{t6}]
Let $\delta=(k+1)^{\mu}+1$, where $\mu=\binom{n-k}{k+1}$. Let $d_1>d_2>\cdots>d_N$
be the first $N$ odd primes which are larger than $\delta$, and put
$c=\delta\,d_1d_2\cdots d_D$. This number depends only on $n$ and $k$. Let $q=2^m$,
where $m$ is a prime with $m>d_1$ and $2^m>N$. Then $d_1,\ldots,d_N$ are relatively
prime to $q-1$. Indeed, if a prime $d_j$ divides $2^m-1$, then the multiplicative
order of $2$ modulo $d_j$ divides the prime $m$, and it is not $1$. Hence it is
equal to $m$. This is not possible, since the order is at most $d_j-1<m$.

By Theorem \ref{t:dkl} there exists a set $S\subseteq\F_q^N$ with
$q^{N-D}=q^{n-2k}$ elements such that each algebraic set in $\K^N$ of dimension $D$
and degree at most $\delta$ contains at most $c$ elements of $S$. We consider the
elements of $S$ as $k\times(n-k)$ matrices with entries in $\F_q$.

Let $T$ be a subspace of dimension $k+1$ of $\F_q^n$, and let $\Lambda$ be the set
of the vectors in $\K^N$ whose last $N-D$ entries are zero. Then $\Lambda$ is an
algebraic set of dimension $D$ and degree $1$. Each component of
$B_T\cup\Lambda$ is a component of $B_T$ or of $\Lambda$. Hence, by Lemma
\ref{l:bt}(ii), the set $B_T\cup\Lambda$ is an algebraic set of dimension $D$ and
of degree at most $\delta$. Therefore $B_T$ contains at most $c$ elements of $S$. By Lemma
\ref{l:bt}(i), the subspace $T$ has a nonzero common element with $U_A$ for at most
$c$ matrices $A\in S$.

Let $A'\in S$, and let $T$ be a subspace of dimension $k+1$ which contains $U_{A'}$.
If $A\in S$ and $U_A\cap U_{A'}\ne\{0\}$, then $U_A$ and $T$ have a nonzero common
element. Hence there are at most $c-1$ matrices $A\in S$ with $A\ne A'$ and
$U_A\cap U_{A'}\ne\{0\}$. Therefore we can choose a subset $S'$ of $S$ with at least
$|S|/c$ elements such that $U_A\cap U_{A'}=\{0\}$ for all $A,A'\in S'$ with
$A\ne A'$: we choose the elements of $S'$ one after another, and after each choice
of an element $A'$ we remove from $S$ the element $A'$ and the at most $c-1$
elements $A$ with $U_A\cap U_{A'}\ne\{0\}$. Then $\{U_A:A\in S'\}$ is an
$[n,k,c]_q$-AS family with at least $q^{n-2k}/c$ members. This proves the first
statement of the theorem with $L=c$.

For these values of $q$ we have $\log_q m^{\AS}_q(n,k,c)\ge n-2k-\log_q c$, and the
right-hand side tends to $n-2k$. On the other hand, $m^{\AS}_q(n,k,c)\le
m^{\AAD}_q(n,k,c)$ by Lemma \ref{l:as}. Together with \eqref{bound} this proves
Conjecture \ref{conj} for AS families.
\end{proof}

\section{Comparison with the known results}\label{sec:comp}

In this section we compare our theorems with the known results.

\emph{The case $n=2k+1$.} Families of size $\lfloor q/k\rfloor$ with $L=k$ are
obtained in \cite{PV}. A family of size $q$ with $L=k$ is given in \cite{ADOO}. It
is proved for $k=2$ and $k=3$ in \cite{ADOO} by computing determinants, and for all
$k$ in \cite{DAOO}, see also \cite{DAA}. Theorem \ref{t1}(i) with $r=1$ gives the
same family with a short proof (Remark \ref{r:matrix}). By Theorem \ref{t3}, each
family with more than $k$ members has $L\ge k$. Hence $L=k$ is the smallest possible
value for the families of size $q$ if $q>k$. For $L=k$ the bound \eqref{bound} is
approximately $kq+1$, and Theorem \ref{t4} gives $|\cF|\le q+k+1$. Theorem \ref{t5}
gives families of size $q+1$ and $q+2$ with the same $L=k$, and the bound
$|\cF|\le q+2$ if $k<p$. The proof of Theorem \ref{t5}(ii) shows that the bound
$|\cF|\le q+2$ holds whenever each arc in $\F_q^{k+1}$ has at most $q+1$ elements.
This is true for $k=3$ if $q\ge4$, and for $k=4$ if $q\ge5$, see
\cite[Theorems 17.1 and 18.1]{BL}. It is also true if $q$ is not a prime and
$k\le2p-3$, see \cite[Theorem 10.3]{BL}. Hence for even $q$ the largest size of a
$[2k+1,k,k]_q$-AAD family is exactly $q+2$ if $k=3$ and $q\ge4$, or if $k=4$ and
$q\ge8$. For $k=2$ and even $q$ it is exactly $q+3$ by Theorem \ref{t5}(iii).

\emph{The case $n=t(2\kappa+1)$ and $k=t\kappa$.} Families of size $q^t$ with
$L=\kappa$ were obtained in \cite{DAA}. This is Theorem \ref{t2} with $d=t$. By
Theorem \ref{t3}, $L=\kappa$ is the smallest possible value for a family with more
than $\kappa$ members, and Theorem \ref{t4} gives $|\cF|\le q^t+\kappa+1$. Theorem
\ref{t5}(i) over the field $\F_{q^t}$ and Lemma \ref{l:field} give families of size
$q^t+1$ for odd $q$ and $q^t+2$ for even $q$.

\emph{The case $k=1$.} Families of size $q^{n-2}$ with $L=n-1$ were obtained in
\cite{LPVW}. Theorem \ref{t1} gives $L=n-2$, and $L=n-3$ if $n\ge4$.

\emph{The case $k=2$.} Families of size $q^{n-4}$ with $L=1+2(n-2)(2n-5)$ are
obtained in \cite{LPVW}. Theorem \ref{t2} gives $L=(n-5)(n-3)$ for odd $n\ge7$, and
$L=\max\{1,(n-6)/2\}$ for even $n$. For example, for $n=7$ we have $L=8$ instead of
$L=91$.

\emph{The cases $n=3k$ and $n=4k$.} Families with $L=1$ of size $q^k+1$ for odd $q$
and $q^k+2$ for even $q$ were obtained in \cite{OA} for $n=3k$, and of size
$q^{2k}+1$ in \cite{YJ} for $n=4k$. Theorem \ref{t2} gives $L=1$ and the sizes $q^k$
and $q^{2k}$. Hence there is no improvement here. We note that an $[n,k,1]_q$-AAD
family with at least three members is a set of $k$-dimensional subspaces of
$\F_q^n$ such that any three of them generate a subspace of dimension $3k$. For
$n=3k$ these sets are studied in \cite{T}, and it is proved there that such a set
has at most $q^k+1$ members if $q$ is odd, and at most $q^k+2$ members if $q$ is
even, see also \cite{PVV} and \cite[Section 6]{HT}. Hence the families in \cite{OA}
have the largest possible size for all $q$.

\emph{The other cases.} By Lemma \ref{l:field}, Conjecture \ref{conj} for AAD
families and the pair $(n,k)$ follows from the same conjecture for the pair
$(n/d,k/d)$, where $d$ is a common divisor of $n$ and $k$. Hence the results above
give the conjecture for AAD families if $k$ divides $n$, if $k$ is even and $k/2$
divides $n$, and if $n-2k$ divides $k$. To our knowledge it was open in all other
cases, see also \cite[Section 1.1]{DAA}. The first open case was $n=8$ and $k=3$.
We present the values of $L$ for some small $n$ and $k$ in Table \ref{table}.

\begin{table}[ht]
\caption{The value of $L$ for AAD families of size $q^{n-2k}$.}\label{table}
\begin{tabular}{c|c|c|c}
$(n,k)$ & $L$ in Theorem \ref{t2} & $L\ge$ in Theorem \ref{t3} & known before\\\hline
$(5,2)$ & $2$ & $2$ & $L=2$ \cite{ADOO}\\
$(7,2)$ & $8$ & $1$ & $L=91$ \cite{LPVW}\\
$(7,3)$ & $3$ & $3$ & $L=3$ \cite{ADOO}\\
$(8,3)$ & $6$ & $2$ & open\\
$(10,3)$ & $45$ & $1$ & open\\
$(10,4)$ & $2$ & $2$ & $L=2$ \cite{DAA}\\
$(11,4)$ & $40$ & $2$ & open
\end{tabular}
\end{table}

\emph{AS families.} It is proved in \cite{LPVW} by a random choice that there exist
$[n,k,L]_q$-AS families of size approximately $q^{\,n-2k-(n-k)(k+1)/(L+1)}$. Here
the exponent is smaller than $n-2k$ for each fixed $L$. Conjecture \ref{conj} for
AS families was known for $k=1$ and for $n=2k+1$, see \cite{LPVW}. Theorem \ref{t6}
gives the exponent $n-2k$ for all $n>2k$. We note that an $[n,k,L]_q$-AS family is
a weak $(k+1,L)$ subspace design in the sense of \cite[Definition 2]{GK}, see
\cite[Section 1.1]{LPVW}. By \cite[Section 1.1]{LPVW}, the subspace designs in
\cite{GK} give $[n,k,L]_q$-AS families of size approximately $q^e$ with
$e=\lfloor(n-k)/(k+1)\rfloor$. Here $e=n-2k$ only for $n=2k+1$. Let $n=2k+1$. By
\cite[Corollary 21]{FS}, a $[2k+1,k,L]_q$-AS family with more than $L$ members
satisfies
\[
L\ge k+\sum_{j=1}^{k}\lfloor k/j\rfloor ,
\]
if $q$ is larger than the right-hand side. For AAD families with more than $k$
members, the smallest possible value is $L=k$.

\emph{Computations.} We verified Theorem \ref{t1} by computer for some small values
of $q$, $k$ and $r$, and the families in Theorem \ref{t5}(i) for $q\le16$. For
example, for $(n,k)=(8,3)$ the exact value of $L$ for the family
$\{U_g:g\in\cG_1\}$ is $5,6,9,12$ for $q=3,4,5,7$. Hence the value $L=12$ in Theorem
\ref{t1}(i) cannot be improved for this family. By a computer search, the largest
$[5,2,2]_3$-AAD family has $5$ members. This is the bound $q+2$ in Theorem
\ref{t5}(ii). For $q=5$ and $q=7$ the families with $q+1$ members in Theorem
\ref{t5}(i) with $k=2$ cannot be enlarged by one more subspace.

\end{document}